\documentclass[11pt]{amsart}

\author[C.~Sanna]{Carlo Sanna}
\address{\parbox{\linewidth}{
        Department of Mathematical Sciences, Politecnico di Torino\\
        Corso Duca degli Abruzzi 24, 10129 Torino, Italy\\[-8pt]}}
\email{carlo.sanna@polito.it}

\title{Counting Jordan--P{\'o}lya numbers}

\usepackage{amsmath}
\usepackage{amssymb}
\usepackage{amsthm}
\usepackage{bm}
\usepackage{booktabs}
\usepackage{placeins}
\usepackage[left=1.15in, right=1.15in, top=.72in, bottom=.72in]{geometry}
\usepackage{xcolor}
\usepackage[colorlinks=true]{hyperref}
\usepackage{comment}
\usepackage{enumitem}
\setlist[enumerate]{label=(\roman*),labelindent=1em,itemsep=0.5em,topsep=0.5em}

\newtheorem{theorem}{Theorem}[section]

\newtheorem{lemma}[theorem]{Lemma}
\theoremstyle{remark}

\DeclareMathOperator{\Li}{Li}

\begin{document}

\begin{abstract}
    A \emph{Jordan--P{\'o}lya number} is a positive integer that can be written as a product of factorials.
    This paper provides upper and lower bounds on the counting function of Jordan--P{\'o}lya numbers, improving some previous results by De~Koninck, Doyon, Razafindrasoanaivolala, and Verreault [Bounds for the counting function of the Jordan--P{\'o}lya numbers, Arch. Math. (Brno) \textbf{56} (2020), no.~3, 141--152].
\end{abstract}

\maketitle

\section{Introduction}

A \emph{Jordan--P{\'o}lya number} is a positive integer $n$ that can be written as a product of factorials, that is, as
\begin{equation}\label{equ:jordan-polya-definition}
    n = n_1! \cdots n_k!
\end{equation}
for some positive integers $n_1, \dots, n_k$.
The first Jordan--P{\'o}lya numbers are
\begin{align*}
    1, \;\; 2, \;\; 4, \;\; 6, \;\; 8, \;\; 12, \;\; 16, \;\; 24, \;\; 32, \;\; 36, \;\; 48, \;\; 64, \;\; 72, \;\; 96, \;\; 120, \;\; 128, \;\; 144, \;\; 192, \;\;\ldots
\end{align*}
For more terms, see sequence A001013 of the OEIS~\cite{OEIS}.
Jordan--P{\'o}lya numbers appear in a simple combinatorial problem.
Given $k$ sets of $n_1, \dots, n_k$ elements, the number of ways to arrange, independently, the elements of each set in a row is equal to the right-hand side of~\eqref{equ:jordan-polya-definition}.
Several authors have studied Jordan--P{\'o}lya numbers that are themselves factorials.
More precisely, consider the equation
\begin{equation}\label{equ:factorial-as-products-of-factorials}
    m! = m_1! \cdots m_h!
\end{equation}
in unknown integers $m > m_1 \geq m_2 \geq \cdots \geq m_h \geq 2$ and $h \geq 2$.
Then~\eqref{equ:factorial-as-products-of-factorials} has infinitely many \emph{trivial} solutions, which are obtained by picking arbitrary integers $m_2 \geq \cdots \geq m_h \geq 2$ with $(h, m_2) \neq (2, 2)$, and setting $m := m_2! \cdots m_h!$ and $m_1 := m - 1$, as can be readily checked.
Besides these trivial solutions, the only known nontrivial solutions are
\begin{equation}\label{equ:non-trivial-solutions}
    9! = 2! \cdot 3!^2 \cdot 7! , \quad
    10! = 6! \cdot 7! , \quad
    10! = 3! \cdot 5! \cdot 7! , \quad
    16! = 2! \cdot 5! \cdot 14!
\end{equation}
Hickerson conjectured (see \cite[p.~28]{MR0422146}) that the solutions in \eqref{equ:non-trivial-solutions} are the only nontrivial ones.
Erd\H{o}s problem~373~\cite{Erdos373} asks for a proof that there are only finitely many nontrivial solutions.
Luca~\cite{MR2373957} proved that if the $abc$ conjecture is true then \eqref{equ:factorial-as-products-of-factorials} has only finitely many nontrivial solutions.
In another direction, Erd\H{o}s and Graham~\cite{MR0460262} proved that the number of distinct integers of the form \eqref{equ:jordan-polya-definition} with
\begin{equation*}
    n_1 < \cdots < n_k \leq y
\end{equation*}
is equal to
\begin{equation*}
    \exp\!\Big((1 + o(1)) \, \frac{y \log \log y}{\log y}\,\Big) ,
\end{equation*}
as $y \to +\infty$.
Let $\mathcal{J}$ be the set of Jordan--P{\'o}lya numbers and define $J(x) := \big|\mathcal{J} \cap [1, x]\big|$ for every real number $x$.
De~Koninck, Doyon, Razafindrasoanaivolala, and Verreault~\cite{MR4156441} proved that
\begin{equation}\label{equ:DKDRV-lower-bound}
    J(x) > \exp\!\Big((2 - o(1)) \, \frac{(\log x)^{1/2}}{\log \log x}\,\Big)
\end{equation}
and
\begin{equation}\label{equ:DKDRV-upper-bound}
    J(x) < \exp\!\Big((4 + o(1)) \, \frac{(\log x)^{1/2} \log \log \log x}{\log \log x}\,\Big)
\end{equation}
as $x \to +\infty$.
The main result of this paper is the following improvement of \eqref{equ:DKDRV-lower-bound} and \eqref{equ:DKDRV-upper-bound}.

\begin{theorem}\label{thm:main}
    The inequality
    \begin{equation}\label{equ:main:1}
        J(x) > \exp\!\Bigg(\!\Big(\frac{4\pi}{6^{1/2}} + o(1)\Big) \, \frac{(\log x)^{1/2}}{\log \log x}\Bigg)
    \end{equation}
    holds as $x \to +\infty$; and the inequality
    \begin{equation}\label{equ:main:2}
        J(x) < \exp\!\Bigg(7.788 \, \frac{(\log x)^{1/2}}{\log \log x}\Bigg)
    \end{equation}
    holds for all sufficiently large $x$.
    (For comparison, note that $4\pi/6^{1/2} = 5.130{...}$)
\end{theorem}

In particular, note that Theorem~\ref{thm:main} determines the order of growth of $\log J(x)$.
A natural question, which is left open, is that of proving an asymptotic formula for $\log J(x)$.
Perhaps the quantity
\begin{equation*}
    J_0(x) := \frac{\log J(x) \log \log x}{(\log x)^{1/2}}
\end{equation*}
converges to a constant as $x \to +\infty$.
Table~\ref{tab:counting} provides some numerical data (the source code used to compute this data is available in a public repository~\cite{Repo}).

\begin{table}[ht]
    \centering
    \caption{Numerical values of $J(x)$ and $J_0(x)$ for $x$ at powers of $10$.}
    \label{tab:counting}
    \begin{tabular}{lrl|lrl|lrl}
        \toprule
        $x$ & $J(x)$ & $J_0(x)$ & $x$ & $J(x)$ & $J_0(x)$ & $x$ & $J(x)$ & $J_0(x)$ \\
        \midrule
        $10^{1}$ & $5$ & $0.884{...}$ & $10^{21}$ & $11986$ & $5.238{...}$ & $10^{41}$ & $319057$ & $5.931{...}$ \\
        $10^{2}$ & $14$ & $1.878{...}$ & $10^{22}$ & $14667$ & $5.290{...}$ & $10^{42}$ & $364842$ & $5.953{...}$ \\
        $10^{3}$ & $31$ & $2.525{...}$ & $10^{23}$ & $17859$ & $5.340{...}$ & $10^{43}$ & $416389$ & $5.975{...}$ \\
        $10^{4}$ & $58$ & $2.970{...}$ & $10^{24}$ & $21640$ & $5.387{...}$ & $10^{44}$ & $474321$ & $5.996{...}$ \\
        $10^{5}$ & $102$ & $3.330{...}$ & $10^{25}$ & $26088$ & $5.432{...}$ & $10^{45}$ & $539272$ & $6.016{...}$ \\
        $10^{6}$ & $164$ & $3.602{...}$ & $10^{26}$ & $31291$ & $5.474{...}$ & $10^{46}$ & $612064$ & $6.036{...}$ \\
        $10^{7}$ & $250$ & $3.823{...}$ & $10^{27}$ & $37379$ & $5.514{...}$ & $10^{47}$ & $693495$ & $6.055{...}$ \\
        $10^{8}$ & $367$ & $4.008{...}$ & $10^{28}$ & $44477$ & $5.553{...}$ & $10^{48}$ & $784408$ & $6.074{...}$ \\
        $10^{9}$ & $528$ & $4.174{...}$ & $10^{29}$ & $52691$ & $5.589{...}$ & $10^{49}$ & $885831$ & $6.092{...}$ \\
        $10^{10}$ & $735$ & $4.314{...}$ & $10^{30}$ & $62214$ & $5.624{...}$ & $10^{50}$ & $998875$ & $6.110{...}$ \\
        $10^{11}$ & $1004$ & $4.438{...}$ & $10^{31}$ & $73220$ & $5.658{...}$ & $10^{51}$ & $1124620$ & $6.127{...}$ \\
        $10^{12}$ & $1352$ & $4.551{...}$ & $10^{32}$ & $85888$ & $5.690{...}$ & $10^{52}$ & $1264345$ & $6.144{...}$ \\
        $10^{13}$ & $1805$ & $4.658{...}$ & $10^{33}$ & $100425$ & $5.721{...}$ & $10^{53}$ & $1419481$ & $6.160{...}$ \\
        $10^{14}$ & $2366$ & $4.752{...}$ & $10^{34}$ & $117074$ & $5.751{...}$ & $10^{54}$ & $1591485$ & $6.176{...}$ \\
        $10^{15}$ & $3065$ & $4.838{...}$ & $10^{35}$ & $136131$ & $5.780{...}$ & $10^{55}$ & $1781919$ & $6.192{...}$ \\
        $10^{16}$ & $3932$ & $4.918{...}$ & $10^{36}$ & $157860$ & $5.807{...}$ & $10^{56}$ & $1992592$ & $6.207{...}$ \\
        $10^{17}$ & $4997$ & $4.991{...}$ & $10^{37}$ & $182572$ & $5.834{...}$ & $10^{57}$ & $2225481$ & $6.221{...}$ \\
        $10^{18}$ & $6284$ & $5.059{...}$ & $10^{38}$ & $210641$ & $5.859{...}$ & $10^{58}$ & $2482551$ & $6.236{...}$ \\
        $10^{19}$ & $7845$ & $5.122{...}$ & $10^{39}$ & $242453$ & $5.884{...}$ & $10^{59}$ & $2766035$ & $6.250{...}$ \\
        $10^{20}$ & $9731$ & $5.182{...}$ & $10^{40}$ & $278430$ & $5.908{...}$ & $10^{60}$ & $3078439$ & $6.264{...}$ \\
        \bottomrule
    \end{tabular}
\end{table}

The rest of this paper is structured as follows.
Section~\ref{sec:notation} provides the general notation; Section~\ref{sec:preliminaries} collects some preliminary results; Sections~\ref{sec:lower} and \ref{sec:upper} provide the proofs of the lower and upper bounds of Theorem~\ref{thm:main}, respectively; and Section~\ref{sec:numerical} gives some numerical considerations.

\subsection*{Statement of AI usage}

The proof of Theorem~\ref{thm:main} was produced by Claude Opus 5.5.
More precisely, Claude provided a one-shot proof of \eqref{equ:main:1} and of a weaker version of \eqref{equ:main:2}, with $4\pi = 12.566{...}$ in place of $7.788$.
The human author, in extended conversation with Claude, improved and simplified the initial proof (which was quite cryptic).

\subsection*{Acknowledgments}

C.~Sanna is a member of GNSAGA of INdAM and of CrypTO, the group of Cryptography and Number~Theory of Politecnico di Torino.

\section{Notation}\label{sec:notation}

Employ the Bachmann--Landau ``Big Oh'' and ``little oh'' notations $O$ and $o$, as well as the associated Vinogradov symbols $\ll$ and $\gg$, with their usual meanings.
Any dependence of the implied constants is explicitly stated or indicated with subscripts.
The letters $p,q,r$, with or without subscripts, are reserved for prime numbers.
Let $\nu_p$ denote the $p$-adic valuation.
For every real number $x$, let $\lfloor x \rfloor$ denote the \emph{integer part} of $x$, that is, the greatest integer not exceeding $x$, and let $\pi(x)$ denote the prime-counting function, i.e., the number of primes not exceeding $x$.
For every integer $m \geq 2$, let $P^+(m)$ denote the greatest prime factor of $m$.
Let $\mathrm{e} = 2.718{...}$ denote the base of the natural logarithm.

\section{Preliminaries}\label{sec:preliminaries}

The following result is a Tauberian theorem of the exponential type due to Hardy and Ramanujan~\cite[Theorem~A]{MR2280877}.
(For a much more general result of this kind, see Kohlbecker's Tauberian theorem~\cite[Theorem~4.12.1]{MR1015093}.)

\begin{theorem}\label{thm:tauberian}
    Let $(a_n)_{n \geq 1}$ be a sequence of nonnegative real numbers.
    Suppose that the Dirichlet series $F(s) := \sum_{n = 1}^\infty a_n / n^s$ converges for every real number $s > 0$ and that there exist real numbers $A > 0$, $\alpha > 0$, and $\beta$ such that
    \begin{equation*}
        \log F(s) \sim \frac{A}{s^\alpha \big(\!\log(1/s)\big)^\beta}
    \end{equation*}
    as $s \to 0^+$.
    Then
    \begin{equation*}
        \log\!\Big(\sum_{n \,\leq\, x} a_n\Big) \sim \frac{B (\log x)^{\alpha/(1 + \alpha)}}{(\log \log x)^{\beta/(1 + \alpha)}}
    \end{equation*}
    as $x \to +\infty$, where
    \begin{equation*}
        B := A^{1/(1 + \alpha)} \alpha^{-\alpha/(1 + \alpha)} (1 + \alpha)^{1 + \beta/(1 + \alpha)} .
    \end{equation*}
\end{theorem}

The following lemma is due to De~Koninck et~al.~\cite[cf.~Lemma~5]{MR4156441} and gives an inequality for the exponents in the prime factorization of a factorial.

\begin{lemma}\label{lem:ratio}
    Let $m$ be a positive integer and let $p \leq q$ be prime numbers.
    Then
    \begin{equation*}
        \nu_p(m!) \geq \nu_q(m!) \left\lfloor \frac{q}{p} \right\rfloor .
    \end{equation*}
\end{lemma}

The next lemma provides two inequalities for the exponents in the prime factorization of a Jordan--P{\'o}lya number.

\begin{lemma}\label{lem:jordan-polya-valuations}
    Let $n$ be a Jordan--P{\'o}lya number and let $p \leq q$ be prime numbers.
    Then
    \begin{equation}\label{equ:jordan-polya-valuations:1}
        \nu_p(n) \geq \nu_q(n) .
    \end{equation}
    Moreover, if $q > \mathrm{e}^4$ then
    \begin{equation}\label{equ:jordan-polya-valuations:2}
        \nu_q(n) \leq \frac{\log n}{q (\log q - 4)} .
    \end{equation}
    (The constants $\mathrm{e}^4$ and $4$ are immaterial and could certainly be improved.)
\end{lemma}
\begin{proof}
    Since $n$ is a Jordan--P{\'o}lya number, there exist positive integers $n_1, \dots, n_k$ such that
    \begin{equation}\label{equ:jordan-polya-valuations:3}
        n = \prod_{i \,=\, 1}^k n_i! \, .
    \end{equation}
    From~\eqref{equ:jordan-polya-valuations:3} and Lemma~\ref{lem:ratio} it follows that
    \begin{equation}\label{equ:jordan-polya-valuations:4}
        \nu_p(n) = \sum_{i \,=\, 1}^k \nu_p(n_i!)
        \geq \sum_{i \,=\, 1}^k \nu_q(n_i!) \left\lfloor \frac{q}{p} \right\rfloor
        = \nu_q(n) \left\lfloor \frac{q}{p} \right\rfloor ,
    \end{equation}
    which in turn implies \eqref{equ:jordan-polya-valuations:1} by recalling that $p \leq q$.

    It remains to prove \eqref{equ:jordan-polya-valuations:2}.
    Assume that $q > \mathrm{e}^4$.
    Applying \eqref{equ:jordan-polya-valuations:4} with $p = r$ for every prime number $r \leq q$ gives
    \begin{equation}\label{equ:jordan-polya-valuations:5}
        \log n \geq \sum_{r \,\leq\, q} \nu_r(n) \log r
            \geq \nu_q(n) \sum_{r \,\leq\, q} \left\lfloor \frac{q}{r} \right\rfloor \log r
            \geq \nu_q(n) \sum_{r \,\leq\, q} \left( \frac{q}{r} - 1 \right) \log r .
    \end{equation}
    From explicit versions of Mertens' first theorem~\cite[Chapter~I.1, Theorem~1.8]{MR3363366} and Chebyshev's estimate~\cite[Chapter~I.1, Theorem~1.4]{MR3363366}, it follows that
    \begin{equation}\label{equ:jordan-polya-valuations:6}
        \sum_{r \,\leq\, q} \frac{\log r}{r} > \log q - 1 - \log 4 ,
    \end{equation}
    and
    \begin{equation}\label{equ:jordan-polya-valuations:7}
        \sum_{r \,\leq\, q} \log r \leq q \log 4 .
    \end{equation}
    Combining \eqref{equ:jordan-polya-valuations:5}, \eqref{equ:jordan-polya-valuations:6}, and \eqref{equ:jordan-polya-valuations:7} yields
    \begin{equation*}
        \log n \geq \nu_q(n) \, q \, (\log q - 1 - 2\log 4) \geq \nu_q(n) \, q \, (\log q - 4) ,
    \end{equation*}
    which (recalling that $q > \mathrm{e}^4$) implies~\eqref{equ:jordan-polya-valuations:2}, as desired.
\end{proof}

For every real number $t > 0$ define
\begin{equation*}
    \varphi(t) := -\log(1 - \mathrm{e}^{-t})
    \quad\text{ and }\quad
    \sigma(t) := \log\!\Big(\int_0^{+\infty} s^t \mathrm{e}^{-s} \mathrm{d} s \Big).
\end{equation*}
The next lemma collects some basic properties of the functions $\varphi$ and $\sigma$.

\begin{lemma}\label{lem:basic-calculus}
    The following properties hold.
    \begin{enumerate}
        \item\label{lem:basic-calculus:ite:1} $\varphi(t) > 0$ for every real number $t > 0$.
        \item\label{lem:basic-calculus:ite:2} $\varphi$ is strictly decreasing over $(0, +\infty)$.
        \item\label{lem:basic-calculus:ite:3} $\varphi(t) \sim \mathrm{e}^{-t}$ as $t \to +\infty$.
        \item\label{lem:basic-calculus:ite:4} $\varphi$ is differentiable over $(0, +\infty)$ and $\varphi^\prime(t) = -1 / (\mathrm{e}^t - 1)$ for every real number $t > 0$.
        \item\label{lem:basic-calculus:ite:5} $\sigma(n) = \log n!$ for all integers $n \geq 1$.
        \item\label{lem:basic-calculus:ite:6} $\sigma$ is strictly increasing over $[1, +\infty)$.
        \item\label{lem:basic-calculus:ite:7} $\sigma(t) \sim t \log t$ as $t \to +\infty$.
        \item\label{lem:basic-calculus:ite:8} $\sigma$ is differentiable with continuous derivative over ${(0, +\infty)}$.
    \end{enumerate}
\end{lemma}
\begin{proof}
    Properties \ref{lem:basic-calculus:ite:1}--\ref{lem:basic-calculus:ite:4} follow by basic calculus, while \ref{lem:basic-calculus:ite:5}--\ref{lem:basic-calculus:ite:8} are well-known properties of the (logarithm of the) Euler gamma function (see, e.g., \cite[Chapter~II.0]{MR3363366}); with \ref{lem:basic-calculus:ite:7} being the Stirling approximation.
\end{proof}

The following lemma is an instance of the well-known \emph{Rankin method}~\cite[cf.~Chapter~I.5, Section~5.1]{MR3363366}.

\begin{lemma}\label{lem:rankin-method}
    Let $w_1, \dots, w_k, \beta > 0$ and $y \geq 0$ be real numbers and let $N$ be the number of tuples $(a_1, \dots, a_k)$ of nonnegative integers such that
    \begin{equation}\label{equ:rankin-method:1}
        \sum_{i \,=\, 1}^k a_i w_i \leq y .
    \end{equation}
    Then
    \begin{equation}\label{equ:rankin-method:2}
        \log N \leq \beta y + \sum_{i \,=\, 1}^k \varphi(\beta w_i) .
    \end{equation}
\end{lemma}
\begin{proof}
    Note that
    \begin{equation}\label{equ:rankin-method:3}
        N \leq \sum_{a_1, \dots, a_k \,\geq\, 0} \exp\!\Bigg(\beta\Big(y - \sum_{i \,=\, 1}^k a_i w_i\Big)\!\Bigg) ,
    \end{equation}
    since the contribution to the right-hand side of \eqref{equ:rankin-method:3} is at least $1$ for every tuple $(a_1, \dots, a_k)$ that satisfies \eqref{equ:rankin-method:1}, while the contribution of the other tuples is positive.
    Furthermore,
    \begin{align}\label{equ:rankin-method:4}
        \sum_{a_1, \dots, a_k \,\geq\, 0} & \exp\!\Big({-}\beta\sum_{i \,=\, 1}^k a_i w_i\Big)
        = \sum_{a_1, \dots, a_k \,\geq\, 0} \; \prod_{i \,=\, 1}^k \mathrm{e}^{-\beta a_i w_i} \nonumber \\
        &= \prod_{i \,=\, 1}^k \Big(\sum_{a_i \,=\, 0}^\infty \mathrm{e}^{-\beta a_i w_i}\Big)
        = \prod_{i \,=\, 1}^k (1 - \mathrm{e}^{-\beta w_i})^{-1} .
    \end{align}
    Combining \eqref{equ:rankin-method:3} and \eqref{equ:rankin-method:4} yields \eqref{equ:rankin-method:2}, as desired.
\end{proof}

The next lemma provides an upper bound for the number of certain restricted nonincreasing integer tuples.
(Tuples of this kind were studied, e.g., by Pemantle and Wilf~\cite{MR2505102}.)

\begin{lemma}\label{lem:monotone-tuples}
    Let $B_1, \dots, B_k$ be nonnegative real numbers, let $w_1 \leq \cdots \leq w_k$ be positive real numbers, and let $N$ be the number of integer tuples $(b_1, \dots, b_k)$ such that $b_1 \geq \cdots \geq b_k \geq 0$ and $b_i \leq B_i$ for every $i \in \{1, \dots, k\}$.
    Then
    \begin{equation}\label{equ:monotone-tuples:1}
        \log N \leq \sum_{i \,=\, 1}^k \big(B_i (w_i - w_{i - 1}) + \varphi(w_i) \big) ,
    \end{equation}
    where $w_0 := 0$.
\end{lemma}
\begin{proof}
    Note that integer tuples $(b_1, \dots, b_k)$ such that $b_1 \geq \cdots \geq b_k \geq 0$ are in one-to-one correspondence with integer tuples $(a_1, \dots, a_k)$ such that $a_1, \dots, a_k \geq 0$, via $a_i = b_i - b_{i + 1}$ for every $i \in \{1, \dots, k\}$, where $b_{k + 1} := 0$.
    Furthermore, if $b_i \leq B_i$ for every $i \in \{1, \dots, k\}$ then
    \begin{equation}\label{equ:monotone-tuples:2}
        \sum_{i \,=\, 1}^k a_i w_i
            = \sum_{i \,=\, 1}^k (b_i - b_{i + 1}) w_i
            = \sum_{i \,=\, 1}^k b_i (w_i - w_{i - 1})
            \leq \sum_{i \,=\, 1}^k B_i (w_i - w_{i - 1}) ,
    \end{equation}
    where the second equality is Abel's summation (recall $w_0 = 0$ and $b_{k+1} = 0$) and the inequality uses $b_i \leq B_i$ and $w_i - w_{i-1} \geq 0$.
    Now \eqref{equ:monotone-tuples:1} follows from \eqref{equ:monotone-tuples:2} and Lemma~\ref{lem:rankin-method} applied with $\beta := 1$ and $y := \sum_{i=1}^k B_i (w_i - w_{i-1})$.
\end{proof}

For every integer $n \geq 1$, let $H_n := \sum_{k \leq n} 1 / k$ be the $n$th \emph{harmonic number}.
For every real number $t > 0$, define the integral
\begin{equation}\label{equ:curious-integral}
    I(t) := \int_t^{+\infty} \! \varphi(s) H_{\lfloor s / t\rfloor} \mathrm{d}{s} .
\end{equation}
Note that the integral in~\eqref{equ:curious-integral} converges in light of Lemma~\ref{lem:basic-calculus}\ref{lem:basic-calculus:ite:3} and the bound $H_n \leq 1 + \log n$.

\begin{lemma}\label{lem:multisets}
    Let $y > 0$ be a real number, let $\alpha_1, \alpha_2 > 0$ be fixed real numbers, let $\mathcal{M}$ be the set of integers $m \geq 2$ such that $P^+(m) > \alpha_1 y^{1/2}$, and let $N$ be the number of sequences $(k_m)_{m \in \mathcal{M}}$ of nonnegative integers such that
    \begin{equation}\label{equ:multisets:1}
        \sum_{m \,\in\, \mathcal{M}} k_m \log m! \leq y .
    \end{equation}
    Then
    \begin{equation}\label{equ:multisets:2}
        \log N \leq \left(\frac{I(\alpha_1 \alpha_2)}{\alpha_2} + \alpha_2 + o(1)\right) \! \frac{2 y^{1/2}}{\log y}
    \end{equation}
    as $y \to +\infty$ (and $\alpha_1, \alpha_2$ stay fixed).
\end{lemma}
\begin{proof}
    Hereafter, suppose that $y$ is sufficiently large.
    Also, the implied constants may depend on $\alpha_1$ and $\alpha_2$, and the little oh's $o(1)$ are meant as $y \to +\infty$.
    Note that $\log m! \leq y$ only for finitely many integers $m \geq 2$, so that $N$ is indeed a finite number.
    Let $\beta := 2 \alpha_2 / (y^{1/2}\log y)$ and
    \begin{equation}\label{equ:multisets:3}
        S := \sum_{m \,\in\, \mathcal{M}} \varphi\big(\beta \, \sigma(m)\big) .
    \end{equation}
    Note that the series in \eqref{equ:multisets:3} converges because of Lemma~\ref{lem:basic-calculus}\ref{lem:basic-calculus:ite:3} and \ref{lem:basic-calculus:ite:7}.
    Applying Lemma~\ref{lem:rankin-method} to the finitely many weights $w_m := \log m!$ with $m \in \mathcal{M}$ and $\log m! \leq y$ (since all other coefficients $k_m$ are forced to be $0$), then using Lemma~\ref{lem:basic-calculus}\ref{lem:basic-calculus:ite:1} to extend the sum of the $\varphi(\beta w_m)$ to all $m \in \mathcal{M}$, also taking into account Lemma~\ref{lem:basic-calculus}\ref{lem:basic-calculus:ite:5}, yields
    \begin{equation*}
        \log N \leq \frac{2 \alpha_2 y^{1/2}}{\log y} + S .
    \end{equation*}
    Hence, in order to prove~\eqref{equ:multisets:2}, it suffices to show that
    \begin{equation}\label{equ:multisets:4}
        S \leq \left(\frac{I(\alpha_1 \alpha_2)}{\alpha_2} + o(1)\right) \! \frac{2 y^{1/2}}{\log y} .
    \end{equation}
    Split $S$ into the series $S_1$ consisting of the terms with $m > y^{1/2} \log y$ and the series $S_2$ consisting of the remaining terms.

    The first step is to show that $S_1$ is negligible.
    By Lemma~\ref{lem:basic-calculus}\ref{lem:basic-calculus:ite:7}, if $m$ is an integer (or, more generally, a real number) such that $m \geq y^{1/2} \log y$, then
    \begin{equation*}
        \sigma(m) > \tfrac1{2} m \log m > \tfrac1{4} m \log y
    \end{equation*}
    and so
    \begin{equation}\label{equ:multisets:5}
        \beta\, \sigma(m) > \tfrac1{2} \alpha_2 m / y^{1/2} .
    \end{equation}
    From \eqref{equ:multisets:5}, Lemma~\ref{lem:basic-calculus}\ref{lem:basic-calculus:ite:2} and \ref{lem:basic-calculus:ite:3}, it follows that
    \begin{align}\label{equ:multisets:6}
        S_1 &\leq \sum_{m \,>\, y^{1/2} \log y} \varphi\big(\beta \, \sigma(m)\big)
            \leq \sum_{m \,>\, y^{1/2} \log y} \varphi\big(\tfrac1{2} \alpha_2 m / y^{1/2}\big) \\
            &\ll \sum_{m \,>\, y^{1/2} \log y} \exp\!\big({-}\tfrac1{2} \alpha_2 m / y^{1/2}\big)
            \leq \frac{\exp\!\big({-}\tfrac1{2} \alpha_2 \log y \big)}{1 - \exp\!\big({-}\tfrac1{2} \alpha_2 / y^{1/2}\big)}
            \ll y^{(1 - \alpha_2)/2} = o\!\left(\frac{y^{1/2}}{\log y}\right) , \nonumber
    \end{align}
    also thanks to the inequality $1 - \mathrm{e}^{-t} \geq \tfrac1{2}t$ holding for all $t \in (0, 1)$.

    It remains to provide an upper bound on $S_2$.
    For every integer $k \geq 1$ and every real number $t > 0$, define
    \begin{equation*}
        P_k := \frac{y^{1/2}\log y}{k} ,
        \quad
        \psi_k(t) := \varphi\big(\beta \, \sigma(k t)\big) ,
        \quad\text{and}\quad
        T_k := \sum_{\alpha_1 y^{1/2} \,<\, p \,\leq\, P_k} \psi_k(p) .
    \end{equation*}
    Since $y$ is large, if $m \in \mathcal{M}$ and $m \leq y^{1/2}\log y$ then there exist a unique integer $k$ and a unique prime number $p$ such that $m = kp$, $1 \leq k < (\log y) / \alpha_1$, and $\alpha_1 y^{1/2} < p \leq P_k$.
    Indeed, the prime $p$ is determined by $p = P^+(m)$, because $m \leq y^{1/2}\log y < \alpha_1^2 y$ implies that $m$ has only one prime factor greater than $\alpha_1 y^{1/2}$, which divides $m$ exactly once.
    As a consequence,
    \begin{equation*}
        S_2 \leq \sum_{k \,<\, (\log y) / \alpha_1} T_k .
    \end{equation*}
    Put $R := \alpha_1 y^{1/2}$.
    Throughout the rest of the proof, let $k$ be an integer such that $1 \leq k < (\log y)/\alpha_1$ and let $t \in [R, P_k]$.
    Moreover, all the little oh's $o(1)$ are uniform in $k$ and in $t$ (or the corresponding variable $s$ later).
    By Lemma~\ref{lem:basic-calculus}\ref{lem:basic-calculus:ite:4}, \ref{lem:basic-calculus:ite:6}, and \ref{lem:basic-calculus:ite:8}, the function $\psi_k$ has a continuous derivative on $[R, P_k]$ (note $kt \geq R > 1$) and
    \begin{equation}\label{equ:multisets:6bis}
        -\psi_k^\prime(t) = \frac{\beta k\,\sigma^\prime(kt)}{\mathrm{e}^{\beta\sigma(kt)} - 1} \geq 0 .
    \end{equation}
    Partial summation over the primes in $(R, P_k]$ yields
    \begin{equation}\label{equ:multisets:10}
        T_k = \big(\pi(P_k) - \pi(R)\big)\,\psi_k(P_k) + \int_R^{P_k} \big(\pi(t) - \pi(R)\big)\big({-}\psi_k^\prime(t)\big)\,\mathrm{d}t .
    \end{equation}
    Since $kP_k = y^{1/2}\log y$, the real-number version of \eqref{equ:multisets:5} gives $\beta\, \sigma(kP_k) > \tfrac12 \alpha_2 \log y$.
    In turn, by Lemma~\ref{lem:basic-calculus}\ref{lem:basic-calculus:ite:2} and \ref{lem:basic-calculus:ite:3}, this implies that $\psi_k(P_k) \ll y^{-\alpha_2/2}$.
    Thus, also since $\pi(P_k) \leq y^{1/2}\log y$, it follows that
    \begin{equation}\label{equ:multisets:10bis}
        \sum_{k \,<\, (\log y) / \alpha_1} \big(\pi(P_k) - \pi(R)\big)\,\psi_k(P_k)
            \ll y^{(1-\alpha_2)/2} (\log y)^2
            = o\Big(\frac{y^{1/2}}{\log y}\Big) .
    \end{equation}
    In the integral of \eqref{equ:multisets:10} substitute $s = \beta\sigma(kt)$, which is a strictly increasing $C^1$ bijection of $[R, P_k]$ onto $[s_k, s_k^\prime]$, where $s_k := \beta\sigma(kR)$ and $s_k^\prime := \beta\sigma(kP_k)$; let $t_k(s)$ denote its inverse. Since $(-\psi_k^\prime(t))\,\mathrm{d}t = \mathrm{d}s/(\mathrm{e}^s - 1)$ by \eqref{equ:multisets:6bis}, it follows that
    \begin{equation}\label{equ:multisets:11}
        \int_R^{P_k} \big(\pi(t) - \pi(R)\big)\big({-}\psi_k^\prime(t)\big)\,\mathrm{d}t
        = \int_{s_k}^{s_k^\prime} \frac{\pi(t_k(s)) - \pi(R)}{\mathrm{e}^s - 1}\,\mathrm{d}s .
    \end{equation}
    Furthermore, from $\alpha_1 y^{1/2} \leq kt \leq y^{1/2}\log y$ and $\alpha_1 y^{1/2} \leq t \leq y^{1/2}\log y$, it follows that
    \begin{equation}\label{equ:multisets:7}
        \log(kt) = \big(\tfrac1{2} + o(1)\big)\log y
        \quad\text{ and }\quad
        \log t = \big(\tfrac1{2} + o(1)\big)\log y .
    \end{equation}
    In turn, since $kt \geq \alpha_1 y^{1/2}$, Lemma~\ref{lem:basic-calculus}\ref{lem:basic-calculus:ite:7} and \eqref{equ:multisets:7} give
    \begin{equation*}
        \sigma(kt) = (1 + o(1))\, kt \log(kt) = (\tfrac12 + o(1))\, kt \log y ,
    \end{equation*}
    that is,
    \begin{equation}\label{equ:multisets:8}
        \beta\,\sigma(kt) = \big(1 + o(1)\big)\, \frac{\alpha_2\, k t}{y^{1/2}} .
    \end{equation}
    By the prime number theorem,
    \begin{equation}\label{equ:multisets:8bis}
        \pi(u) = \frac{u}{\log u} + O\Big(\frac{u}{(\log u)^2}\Big) ,
    \end{equation}
    for every real number $u \geq 2$.
    Also, note that $t \geq R$ implies
    \begin{equation*}
        \frac{t}{\log t} - \frac{R}{\log R}
            \leq \frac{t - R}{\log R} ,
    \end{equation*}
    while $\log R = (\tfrac12 + o(1))\log y$.
    These facts together with \eqref{equ:multisets:8bis}, using $t \geq R$ in its error term, give
    \begin{equation}\label{equ:multisets:9}
        \pi(t) - \pi(R) \leq \frac{(2 + o(1))\,(t - R)}{\log y} + O\Big(\frac{t}{(\log y)^2}\Big) .
    \end{equation}
    Note that \eqref{equ:multisets:8} implies $t_k(s) = (1 + o(1))\, y^{1/2} s/(\alpha_2 k)$, and $R = (y^{1/2}/(\alpha_2 k)) \cdot k\alpha_1\alpha_2$.
    Therefore,
    \begin{equation*}
        t_k(s) - R \leq \frac{y^{1/2}}{\alpha_2 k}\Big( (s - k\alpha_1\alpha_2)^+ + o(1) s \Big)
        \quad\text{ and }\quad
        t_k(s) \ll \frac{y^{1/2} s}{k} ,
    \end{equation*}
    where $u^+ := \max\{u, 0\}$ for every real number $u$.
    Inserting this into \eqref{equ:multisets:9}, the error term $O(t_k(s)/(\log y)^2)$, which is $O(y^{1/2}s/(k(\log y)^2))$, becomes part of the little oh $o(1)s$ term, so that
    \begin{equation}\label{equ:multisets:12}
        \pi(t_k(s)) - \pi(R) \leq \frac{2 y^{1/2}}{\alpha_2\, k \log y}\Big( (1 + o(1))(s - k\alpha_1\alpha_2)^+ + o(1) s \Big) .
    \end{equation}
    If $t = R$ then \eqref{equ:multisets:8} gives $s_k = (1 + o(1))\, k\alpha_1\alpha_2 \geq \tfrac12 k\alpha_1\alpha_2$.
    Since $(s - k\alpha_1\alpha_2)^+ = 0$ for $s \leq k\alpha_1\alpha_2$ and all integrands are nonnegative, the second integral in \eqref{equ:multisets:11} can be upper bounded by enlarging its domain to $[\tfrac12 k\alpha_1\alpha_2, +\infty)$.
    Letting
    \begin{equation*}
        W_k := \int_{k\alpha_1\alpha_2}^{+\infty} \frac{s - k\alpha_1\alpha_2}{\mathrm{e}^s - 1}\,\mathrm{d}s
        \quad\text{ and }\quad
        K_k := \int_{k\alpha_1\alpha_2/2}^{+\infty} \frac{s}{\mathrm{e}^s - 1}\,\mathrm{d}s ,
    \end{equation*}
    from \eqref{equ:multisets:11} and \eqref{equ:multisets:12} it follows that
    \begin{equation}\label{equ:multisets:13}
        \int_R^{P_k} \big(\pi(t) - \pi(R)\big)\big({-}\psi_k^\prime(t)\big)\,\mathrm{d}t
        \leq \Big( \big(1 + o(1)\big) W_k + o(K_k) \Big) \frac{2 y^{1/2}}{\alpha_2\, k \log y} .
    \end{equation}
    Since $1/(\mathrm{e}^s - 1) = -\varphi^\prime(s)$ by Lemma~\ref{lem:basic-calculus}\ref{lem:basic-calculus:ite:4}, integration by parts and Lemma~\ref{lem:basic-calculus}\ref{lem:basic-calculus:ite:3} yield
    \begin{equation*}
        W_k = \Big[{-}(s - k\alpha_1\alpha_2)\,\varphi(s)\Big]_{s \,=\, k\alpha_1\alpha_2}^{+\infty} + \int_{k\alpha_1\alpha_2}^{+\infty} \varphi(s)\,\mathrm{d}s
            = \int_{k\alpha_1\alpha_2}^{+\infty} \varphi(s)\,\mathrm{d}s .
    \end{equation*}
    Consequently, exchanging sum and integral (all terms are nonnegative),
    \begin{equation}\label{equ:multisets:13bis}
        \sum_{k \,=\, 1}^\infty \frac{W_k}{k}
            = \int_{\alpha_1\alpha_2}^{+\infty} \varphi(s) \sum_{1 \,\leq\, k \,\leq\, s/(\alpha_1\alpha_2)} \frac1{k} \,\mathrm{d}s
            = \int_{\alpha_1\alpha_2}^{+\infty} \varphi(s)\, H_{\lfloor s/(\alpha_1\alpha_2)\rfloor}\,\mathrm{d}s
            = I(\alpha_1\alpha_2) .
    \end{equation}
    Since $K_k \ll (1 + k\alpha_1\alpha_2)\,\mathrm{e}^{-k\alpha_1\alpha_2/2}$, it follows that
    \begin{equation}\label{equ:multisets:13tris}
        \sum_{k \,=\, 1}^\infty \frac{K_k}{k} = O(1) .
    \end{equation}
    Summing \eqref{equ:multisets:10} over $k < (\log y)/\alpha_1$, using \eqref{equ:multisets:10bis}, \eqref{equ:multisets:13}, \eqref{equ:multisets:13bis}, and \eqref{equ:multisets:13tris} yields
    \begin{equation*}
        S_2 \leq \frac{2 y^{1/2}}{\alpha_2 \log y}\Big( \big(1 + o(1)\big) I(\alpha_1\alpha_2) + o(1) \Big) + o\!\left(\frac{y^{1/2}}{\log y}\right)
        = \left(\frac{I(\alpha_1\alpha_2)}{\alpha_2} + o(1)\right)\frac{2 y^{1/2}}{\log y} .
    \end{equation*}
    Together with \eqref{equ:multisets:6}, this proves \eqref{equ:multisets:4}, and hence \eqref{equ:multisets:2}.
\end{proof}

\section{Proof of the lower bound}\label{sec:lower}

The proof begins with the same idea as the proof of the lower bound~\eqref{equ:DKDRV-lower-bound} by De Koninck et~al.~\cite{MR4156441}.
Let $\mathcal{J}_{\mathcal{P}}$ be the set of positive integers $n$ that are equal to a product of prime factorials.
More precisely, a positive integer $n$ belongs to $\mathcal{J}_{\mathcal{P}}$ if and only if there exist an integer $k \geq 0$, prime numbers $p_1 > \dots > p_k$, and integers $a_1, \dots, a_k > 0$ such that
\begin{equation}\label{equ:proof-lower-bound:1}
    n = \prod_{i \,=\, 1}^k (p_i!)^{a_i} .
\end{equation}
It is clear that $\mathcal{J}_{\mathcal{P}} \subseteq \mathcal{J}$.
Put $J_{\mathcal{P}}(x) := \big|\mathcal{J}_{\mathcal{P}} \cap [1, x]\big|$, for every real number $x$.
The idea is to prove a lower bound on $J_{\mathcal{P}}(x)$ that, as a direct consequence, implies a lower bound on $J(x)$.
The convenient property of $\mathcal{J}_{\mathcal{P}}$ is that for every $n \in \mathcal{J}_{\mathcal{P}}$ the representation \eqref{equ:proof-lower-bound:1} is unique.
Indeed, it is easy to verify that the primes $p_1, \dots, p_k$ and the exponents $a_1, \dots, a_k$ are uniquely determined by $n$ via the recursions
\begin{equation}\label{equ:proof-lower-bound:2}
    p_j = P^+(n / m_j)
    \quad\text{ and }\quad
    a_j = \nu_{p_j}(n / m_j) ,
    \quad\text{ with }\quad
    m_j := \prod_{i \,=\, 1}^{j - 1} (p_i!)^{a_i} ,
\end{equation}
for $j = 1, 2, \dots, k$ (the empty product is equal to $1$).

For every real number $s > 0$, define the Dirichlet series
\begin{equation}\label{equ:proof-lower-bound:3}
    F(s) := \sum_{n \,\in\, \mathcal{J}_{\mathcal{P}}} \frac1{n^s} .
\end{equation}
Note that, since $\mathcal{J}_{\mathcal{P}} \subseteq \mathcal{J}$ and in light of \eqref{equ:DKDRV-upper-bound}, the Dirichlet series \eqref{equ:proof-lower-bound:3} does indeed converge for every real number $s > 0$.
Now it suffices to prove that
\begin{equation}\label{equ:proof-lower-bound:4}
    \log F(s) \sim \frac{\pi^2}{6} \cdot s^{-1} \big(\!\log(1/s)\big)^{-2}
\end{equation}
as $s \to 0^+$.
Indeed, from~\eqref{equ:proof-lower-bound:4} and Theorem~\ref{thm:tauberian} (with $A = \pi^2/6$, $\alpha = 1$, $\beta = 2$, so that $B = 4\pi/6^{1/2}$) it follows that
\begin{equation*}
    \log J_{\mathcal{P}}(x) \sim \frac{4\pi}{6^{1/2}} \, \frac{(\log x)^{1/2}}{\log \log x}
\end{equation*}
as $x \to +\infty$, which implies \eqref{equ:main:1}, as desired.

In order to prove \eqref{equ:proof-lower-bound:4}, let $s > 0$ be a sufficiently small real number.
The uniqueness of representation \eqref{equ:proof-lower-bound:1} implies the Euler product
\begin{equation}\label{equ:proof-lower-bound:5}
    F(s) = \prod_{p} \left(1 - \frac1{(p!)^s}\right)^{-1} .
\end{equation}
From \eqref{equ:proof-lower-bound:5}, Abel's summation, and Lemma~\ref{lem:basic-calculus}\ref{lem:basic-calculus:ite:4}, \ref{lem:basic-calculus:ite:5}, and \ref{lem:basic-calculus:ite:8}, it follows that
\begin{align}\label{equ:proof-lower-bound:6}
    \log F(s) &= \sum_{p} -\log\!\big(1 - \mathrm{e}^{-s \log (p!)}\big)
    = \sum_{p}\varphi\big(\sigma(p)s\big) \\
    &= \lim_{t \,\to\, +\infty} \pi(t) \, \varphi\big(\sigma(t) s\big) - \int_2^{+\infty} \pi(t) \! \left(\frac{\partial}{\partial t}\, \varphi\big(\sigma(t) s\big)\!\right) \!\mathrm{d} t \nonumber \\
    &= \int_2^{+\infty} \frac{\pi(t) \, \sigma^\prime(t) s}{\mathrm{e}^{\sigma(t)s} - 1}  \,\mathrm{d} t , \nonumber
\end{align}
where the limit vanishes since $\pi(t) \leq t$ and $\varphi(\sigma(t)s) \ll \mathrm{e}^{-s\sigma(t)}$ decays faster than any power of $t$, by Lemma~\ref{lem:basic-calculus}\ref{lem:basic-calculus:ite:3} and \ref{lem:basic-calculus:ite:7}.
Moreover, by Lemma~\ref{lem:basic-calculus}\ref{lem:basic-calculus:ite:6} and \ref{lem:basic-calculus:ite:8}, in the last integral of \eqref{equ:proof-lower-bound:6} it is possible to make the change of variable $u = \sigma(t) s$, which yields
\begin{equation}\label{equ:proof-lower-bound:7}
    \log F(s) = \int_{s \log 2}^{+\infty} \frac{\pi\!\big(\sigma^{-1}(u / s)\big)}{\mathrm{e}^u - 1}  \,\mathrm{d} u .
\end{equation}
Let $Z(s)$ be the integral in \eqref{equ:proof-lower-bound:7}.
The goal is to prove that
\begin{equation}\label{equ:proof-lower-bound:8}
    \lim_{s \,\to\, 0^+} s \big(\!\log(1/s)\big)^2 Z(s) = \frac{\pi^2}{6} ,
\end{equation}
which together with \eqref{equ:proof-lower-bound:7} implies \eqref{equ:proof-lower-bound:4}.
Split $Z(s)$ into the integrals $Z_1(s)$ and $Z_2(s)$ over the domains $[s \log 2, s^{1/2}]$ and ${[s^{1/2}, +\infty)}$, respectively.
The first step is showing that for the computation of \eqref{equ:proof-lower-bound:8} the integral $Z_1(s)$ is negligible.
For every real number $t \geq 2$, Chebyshev's estimate and Lemma~\ref{lem:basic-calculus}\ref{lem:basic-calculus:ite:7} imply that
\begin{equation*}
    \pi(t) \ll \frac{t}{\log t}
    \quad\text{ and }\quad
    \sigma(t) \gg t \log t ,
\end{equation*}
which combined yield that
\begin{equation}\label{equ:proof-lower-bound:9}
    \pi(t) \ll \frac{t \log t}{(\log t)^2} \ll \frac{\sigma(t)}{(\log t)^2} .
\end{equation}
In turn, from \eqref{equ:proof-lower-bound:9} it follows that
\begin{equation}\label{equ:proof-lower-bound:10}
    \pi\!\big(\sigma^{-1}(u / s)\big)
    \ll \frac{u}{s \big(\!\log \sigma^{-1}(u / s)\big)^2} ,
\end{equation}
for all real numbers $u \geq s \log 2$.

If $u \in [s \log 2, s^{1/2}]$ then the bound \eqref{equ:proof-lower-bound:10}, the monotonicity of $\sigma$ (which gives $\sigma^{-1}(u/s) \geq 2$), and the inequality $\mathrm{e}^u \geq 1 + u$ imply that
\begin{equation*}
    \frac{\pi\!\big(\sigma^{-1}(u / s)\big)}{\mathrm{e}^u - 1}
    \ll \frac{u}{s\big(\!\log \sigma^{-1}(u / s)\big)^2 (\mathrm{e}^u - 1)}
    \leq \frac1{s(\log 2)^2}
    \ll \frac1{s} .
\end{equation*}
Thus $Z_1(s) \ll s^{-1/2}$ and consequently
\begin{equation}\label{equ:proof-lower-bound:11}
    \lim_{s \,\to\, 0^+} s \big(\!\log(1/s)\big)^2 Z_1(s) = 0 .
\end{equation}
Now the strategy is to compute the limit of $s \big(\!\log(1/s)\big)^2 Z_2(s)$ as $s \to 0^+$ by using the dominated convergence theorem.
As $t \to +\infty$, the prime number theorem and Lemma~\ref{lem:basic-calculus}\ref{lem:basic-calculus:ite:7} state that
\begin{equation*}
    \pi(t) \sim \frac{t}{\log t}
    \quad\text{ and }\quad \sigma(t) \sim t \log t ,
\end{equation*}
which combined imply that
\begin{equation}\label{equ:proof-lower-bound:12}
    \pi(t) \sim \frac{t \log t}{(\log t)^2}
    \sim \frac{\sigma(t)}{(\log t)^2}
    \sim \frac{\sigma(t)}{(\log \sigma(t))^2} .
\end{equation}
If $u > 0$ is a real number, it follows from \eqref{equ:proof-lower-bound:12} (applied with $t = \sigma^{-1}(u/s) \to +\infty$) that
\begin{equation}\label{equ:proof-lower-bound:13}
    \lim_{s \,\to\, 0^+} s \big(\!\log(1/s)\big)^2 \frac{\pi\!\big(\sigma^{-1}(u / s)\big)}{\mathrm{e}^u - 1}
    = \lim_{s \,\to\, 0^+}  s \big(\!\log(1/s)\big)^2 \frac{u / s}{\big(\!\log(u/s)\big)^2 (\mathrm{e}^u - 1)}
    = \frac{u}{\mathrm{e}^u - 1} ,
\end{equation}
which gives the pointwise convergence of the integrand.

By Lemma~\ref{lem:basic-calculus}\ref{lem:basic-calculus:ite:7}, the inequality $\sigma(t) \leq t^2$ holds for all sufficiently large real numbers $t$.
In turn, by Lemma~\ref{lem:basic-calculus}\ref{lem:basic-calculus:ite:6}, it follows that $\sigma^{-1}(t) \geq t^{1/2}$ for all sufficiently large real numbers $t$.
If $u \geq s^{1/2}$, then $u/s \geq s^{-1/2}$, so $\sigma^{-1}(u/s) \geq s^{-1/4}$ and $\log \sigma^{-1}(u/s) \geq \tfrac14 \log(1/s)$.
This and \eqref{equ:proof-lower-bound:10} imply that
\begin{equation}\label{equ:proof-lower-bound:14}
    s\big(\!\log(1/s)\big)^2 \, \frac{\pi\!\big(\sigma^{-1}(u / s)\big)}{\mathrm{e}^u - 1}
    \ll \frac{\big(\!\log(1/s)\big)^2}{\big(\!\log \sigma^{-1}(u / s)\big)^2} \, \frac{u}{\mathrm{e}^u - 1}
    \ll \frac{u}{\mathrm{e}^u - 1}
\end{equation}
for all real numbers $u \geq s^{1/2}$, where the right-hand side of \eqref{equ:proof-lower-bound:14} is a function of $u$ that is integrable over ${(0,+\infty)}$.

Therefore, by the dominated convergence theorem (applied to the integrand multiplied by the indicator function of $[s^{1/2}, +\infty)$)
\begin{equation}\label{equ:proof-lower-bound:15}
    \lim_{s \,\to\, 0^+} s \big(\!\log(1/s)\big)^2 Z_2(s)
    = \int_0^{+\infty} \frac{u}{\mathrm{e}^u - 1}  \,\mathrm{d} u
    = \frac{\pi^2}{6} ,
\end{equation}
where the last integral is a special case of a classic integral representation of the Riemann zeta function (see, e.g., \cite[bottom of p.~232 and Theorem~3.4]{MR3363366}).
Putting together \eqref{equ:proof-lower-bound:11} and \eqref{equ:proof-lower-bound:15} yields \eqref{equ:proof-lower-bound:8}, as desired.
This completes the proof of the lower bound in Theorem~\ref{thm:main}.

\section{Proof of the upper bound}\label{sec:upper}

Let $\alpha_1, \alpha_2, \alpha_3 > 0$ be fixed constants to be chosen later.
Suppose that $x$ is a sufficiently large real number, put
\begin{equation*}
    y := \log x ,
    \quad
    z := \frac{2 y^{1/2}}{\log y} ,
    \quad\text{and}\quad
    R := \alpha_1 y^{1/2} ,
\end{equation*}
and fix $\varepsilon \in (0, 1)$.
Hereafter, every little oh $o(\cdot)$ is meant as $x \to +\infty$ and all implied constants may depend on $\alpha_1, \alpha_2, \alpha_3$, and $\varepsilon$.
Furthermore, let $n \in \mathcal{J} \cap [1, x]$.

The proof starts from the following observation.
Letting $p_i$ denote the $i$th prime number and setting $k := \pi(R)$, define the vectors
\begin{equation*}
    \bm{u}(n) := \big(\nu_{p_i}(n)\big)_{i \,\leq\, k}
    \quad\text{ and }\quad
    \bm{v}(n) := \big(\nu_{p_i}(n)\big)_{i \,>\, k} \, .
\end{equation*}
Since $n$ is determined by its prime factorization, it follows that
\begin{equation}\label{equ:proof-upper-bound:1}
    J(x) \leq U \cdot V ,
\end{equation}
where $U$ and $V$ are the numbers of distinct vectors $\bm{u}(n)$ and $\bm{v}(n)$, respectively, as $n$ ranges over $\mathcal{J} \cap [1, x]$.
Thus it is a matter of proving upper bounds on $U$ and $V$.

Consider first the upper bound on $U$.
By Lemma~\ref{lem:jordan-polya-valuations} and $\log n \leq y$, there exists a positive integer $i_0 = i_0(\varepsilon)$ such that $i_0 \geq 3$, $p_{i_0} > \mathrm{e}^4$, and
\begin{equation}\label{equ:proof-upper-bound:2}
    \nu_{p_i}(n) \leq \frac{(1 + \varepsilon)y}{p_i \log p_i}
\end{equation}
for all integers $i \geq i_0$.
For every $i \in \{1, \dots, k\}$, define $b_i := \nu_{p_i}(n)$ and
\begin{equation}\label{equ:proof-upper-bound:3}
    B_i :=
    \begin{cases}
        y / \!\log p_i & \text{ if } i < i_0 ; \\
        (1 + \varepsilon)\, y / (p_i \log p_i) & \text{ if } i \geq i_0 .
    \end{cases}
\end{equation}
Then $b_1 \geq \cdots \geq b_k \geq 0$ by \eqref{equ:jordan-polya-valuations:1}, and $b_i \leq B_i$ for every $i \in \{1, \dots, k\}$ by $p_i^{\nu_{p_i}(n)} \leq n \leq x$ for $i < i_0$ and \eqref{equ:proof-upper-bound:2} for $i \geq i_0$.
Thus $U$ does not exceed the number of integer tuples counted in Lemma~\ref{lem:monotone-tuples}.
In order to apply Lemma~\ref{lem:monotone-tuples}, for every $i \in \{0, \dots, k\}$ let
\begin{equation}\label{equ:proof-upper-bound:4}
    w_i := \log\!\Big(1 + \Big(\frac{i}{\alpha_3 z}\Big)^2\,\Big) ,
\end{equation}
so that $w_0 = 0$ and $0 < w_1 < \cdots < w_k$; note that
\begin{equation*}
    \varphi(w_i) = \log\!\Big(1 + \Big(\frac{\alpha_3 z}{i}\Big)^2\,\Big)
\end{equation*}
for $i > 0$; and put
\begin{equation*}
    \Sigma_1 := \sum_{i \,=\, 1}^k \log\!\Big(1 + \frac{\alpha_3^2 z^2}{i^2}\Big)
    \quad\text{ and }\quad
    \Sigma_2 := \sum_{i \,=\, 1}^k B_i (w_i - w_{i - 1}) .
\end{equation*}
Thus applying Lemma~\ref{lem:monotone-tuples} yields
\begin{equation}\label{equ:proof-upper-bound:5}
    \log U \leq \Sigma_1 + \Sigma_2 .
\end{equation}
By the prime number theorem,
\begin{equation}\label{equ:proof-upper-bound:6}
    k = \pi(R) = \big(1 + o(1)\big)\frac{R}{\log R} = \big(1 + o(1)\big)\alpha_1 z .
\end{equation}
Since the summand of $\Sigma_1$ is decreasing in $i$, the sum $\Sigma_1$ can be upper bounded by the corresponding integral, thus
\begin{align}\label{equ:proof-upper-bound:7}
    \Sigma_1 &\leq \int_0^k \log\!\Big(1 + \frac{\alpha_3^2 z^2}{t^2}\Big) \mathrm{d}t
    = \alpha_3 z \int_0^{k/(\alpha_3 z)} \log\!\big(1 + u^{-2}\big)\,\mathrm{d}u \\
    &= \Big( \alpha_3 \int_0^{\alpha_1/\alpha_3} \log\!\big(1 + u^{-2}\big)\,\mathrm{d}u + o(1) \Big) z \nonumber \\
    &= \Big( \alpha_1 \log\!\Big(1 + \Big(\frac{\alpha_3}{\alpha_1}\Big)^2\Big) + 2 \alpha_3 \arctan\!\Big(\frac{\alpha_1}{\alpha_3}\Big) + o(1) \Big) z , \nonumber
\end{align}
where also the substitution $t = \alpha_3 z u$, the asymptotic \eqref{equ:proof-upper-bound:6}, and the antiderivative
\begin{equation*}
    \int \log(1 + u^{-2})\,\mathrm{d}u = u\log(1 + u^{-2}) + 2\arctan u + \text{constant}
\end{equation*}
have been employed.

In order to bound $\Sigma_2$, recall that $i_0 \geq 3$ depends only on $\varepsilon$, and split $\Sigma_2$ into the sum $\Sigma_3$ consisting of terms with $i < i_0$ and the sum $\Sigma_4$ consisting of the remaining terms.
From~\eqref{equ:proof-upper-bound:3} and \eqref{equ:proof-upper-bound:4} it follows that
\begin{equation}\label{equ:proof-upper-bound:8}
    \Sigma_3 = \sum_{1 \,\leq\, i \,<\, i_0} B_i (w_i - w_{i - 1})
        \leq i_0 \cdot \frac{y}{\log 2} \cdot w_{i_0}
        \leq i_0 \cdot \frac{y}{\log 2} \cdot \Big(\frac{i_0}{\alpha_3 z}\Big)^2
        \ll (\log y)^2 = o(z) .
\end{equation}
Note that~\eqref{equ:proof-upper-bound:4} implies that
\begin{equation}\label{equ:proof-upper-bound:9}
    w_i - w_{i - 1}
    = \left[\,\log\!\Big(1 + \Big(\frac{t}{\alpha_3 z}\Big)^2\,\Big)\right]_{t \,=\, i - 1}^i
    = \int_{i - 1}^{i} \frac{2t}{\alpha_3^2 z^2 + t^2}\,\mathrm{d}t
\end{equation}
for all $i \in \{1, \dots, k\}$.
Furthermore, for all integers $i \geq i_0$, from \eqref{equ:proof-upper-bound:3} and Rosser's theorem~\cite{MR1576808}, which states that $p_i > i \log i$, it follows that
\begin{equation}\label{equ:proof-upper-bound:10}
    B_i < (1 + \varepsilon) \, \frac{y}{i (\log i)^2}
        \leq (1 + \varepsilon) \, \frac{y}{t (\log t)^2}
\end{equation}
for all $t \in [i - 1, i]$, since $t \mapsto t(\log t)^2$ is increasing for $t \geq 1$.
(Note that $t \geq 2$.
The condition that $i_0 \geq 3$ is used here and in the first inequality of~\eqref{equ:proof-upper-bound:10}.)
From \eqref{equ:proof-upper-bound:9} and \eqref{equ:proof-upper-bound:10} it follows that
\begin{equation}\label{equ:proof-upper-bound:11}
    \Sigma_4 \leq (1 + \varepsilon) \int_2^k \frac{2y}{(\log t)^2(\alpha_3^2 z^2 + t^2)} \, \mathrm{d}t.
\end{equation}
Let $L$ denote the integral in \eqref{equ:proof-upper-bound:11}.
Split $L$ into the integrals $L_1$ and $L_2$ over $[2, z^{1 - \varepsilon}]$ and $[z^{1-\varepsilon}, k]$, respectively.
On the one hand,
\begin{equation}\label{equ:proof-upper-bound:12}
    L_1 = \int_2^{z^{1 - \varepsilon}} \frac{2y}{(\log t)^2(\alpha_3^2 z^2 + t^2)} \, \mathrm{d}t
    \ll z^{1 - \varepsilon} \cdot \frac{y}{\alpha_3^2 z^2}
    \ll z^{1 - \varepsilon} (\log y)^2 = o(z) .
\end{equation}
On the other hand, for every $t \in [z^{1 - \varepsilon}, k]$,
\begin{equation*}
    \log t \geq (1 - \varepsilon) \log z = (1 - \varepsilon)(\tfrac12 + o(1)) \log y ,
\end{equation*}
so that
\begin{equation*}
    \frac{y}{(\log t)^2} \leq (1 + o(1)) \frac{z^2}{(1 - \varepsilon)^2} ,
\end{equation*}
and consequently
\begin{align}\label{equ:proof-upper-bound:13}
    L_2 &\leq \frac{1 + o(1)}{(1 - \varepsilon)^2} \int_0^k \frac{2z^2}{\alpha_3^2z^2 + t^2}\,\mathrm{d}t
    = \frac{1 + o(1)}{(1 - \varepsilon)^2} \cdot \frac{2z}{\alpha_3} \arctan\!\Big(\frac{k}{\alpha_3 z}\Big) \\
    &= \Big( \frac{2}{(1 - \varepsilon)^2 \alpha_3} \arctan\!\Big(\frac{\alpha_1}{\alpha_3}\Big) + o(1) \Big) z , \nonumber
\end{align}
by \eqref{equ:proof-upper-bound:6}.
Putting together \eqref{equ:proof-upper-bound:8}, \eqref{equ:proof-upper-bound:11}, \eqref{equ:proof-upper-bound:12}, and \eqref{equ:proof-upper-bound:13} gives
\begin{equation}\label{equ:proof-upper-bound:14}
    \Sigma_2 \leq \Big( \frac{2(1 + \varepsilon)}{(1 - \varepsilon)^2 \alpha_3} \arctan\!\Big(\frac{\alpha_1}{\alpha_3}\Big) + o(1) \Big) z .
\end{equation}
Since $\varepsilon \in (0, 1)$ is arbitrary, letting
\begin{align*}
    G(\alpha_1, \alpha_3) := \alpha_1 \log\!\Big(1 + \Big(\frac{\alpha_3}{\alpha_1}\Big)^2\Big) + 2\Big(\alpha_3 + \frac1{\alpha_3}\Big)\arctan\!\Big(\frac{\alpha_1}{\alpha_3}\Big) ,
\end{align*}
from \eqref{equ:proof-upper-bound:5}, \eqref{equ:proof-upper-bound:7}, and \eqref{equ:proof-upper-bound:14} it follows that
\begin{equation}\label{equ:proof-upper-bound:15}
    \log U \leq \big( G(\alpha_1, \alpha_3) + o(1) \big) z .
\end{equation}
Now it is time to prove an upper bound on $V$.
Let $\mathcal{M}$ and $N$ be defined as in Lemma~\ref{lem:multisets}, with $y = \log x$ and the fixed constants $\alpha_1, \alpha_2$.
For every integer $m \geq 2$, let $\mu(m)$ denote the greatest element of $\mathcal{M}$ that does not exceed $m$, if such an element exists, otherwise set $\mu(m) := 0$.
It follows easily that
\begin{equation}\label{equ:proof-upper-bound:16}
    \big(\nu_p(m!)\big)_{p \,>\, R} = \big(\nu_p(\mu(m)!)\big)_{p \,>\, R} .
\end{equation}
Since $n \in \mathcal{J}$, there exist an integer $h \geq 0$ and integers $n_1, \dots, n_h \geq 2$ such that
\begin{equation}\label{equ:proof-upper-bound:17}
    n = \prod_{i \,=\, 1}^h n_i! .
\end{equation}
For every $m \in \mathcal{M}$, let $k_m$ be the number of $i \in \{1, \dots, h\}$ such that $\mu(n_i) = m$.
From \eqref{equ:proof-upper-bound:16} and \eqref{equ:proof-upper-bound:17} it follows that
\begin{equation*}
    \bm{v}(n) = \sum_{i \,=\, 1}^h \big(\nu_p(n_i!)\big)_{p \,>\, R} = \sum_{m \,\in\, \mathcal{M}} k_m \big(\nu_p(m!)\big)_{p \,>\, R} .
\end{equation*}
Moreover, since obviously $\mu(n_i) \leq n_i$, from \eqref{equ:proof-upper-bound:17} it follows that
\begin{equation*}
    \sum_{m \,\in\, \mathcal{M}} k_m \log m! \leq \sum_{i \,=\, 1}^h \log n_i! = \log n \leq y .
\end{equation*}
Thus every vector $\bm{v}(n)$ is obtained from a sequence $(k_m)_{m \in \mathcal{M}}$ counted by $N$, so that $V \leq N$.
Consequently, Lemma~\ref{lem:multisets} implies that
\begin{equation}\label{equ:proof-upper-bound:18}
    \log V \leq \log N \leq \Big( \alpha_2 + \frac{I(\alpha_1\alpha_2)}{\alpha_2} + o(1) \Big) z .
\end{equation}
This provides an upper bound for $V$.

Letting
\begin{equation}\label{equ:proof-upper-bound:19}
    C := 2 \Big(G(\alpha_1, \alpha_3) + \alpha_2 + \frac{I(\alpha_1\alpha_2)}{\alpha_2}\Big)
\end{equation}
and combining \eqref{equ:proof-upper-bound:1}, \eqref{equ:proof-upper-bound:15}, and \eqref{equ:proof-upper-bound:18} yields
\begin{equation*}
    \log J(x) \leq \big(C + o(1)\big) \frac{(\log x)^{1/2}}{\log \log x} .
\end{equation*}
Now it is only a matter of choosing $\alpha_1, \alpha_2, \alpha_3$ that minimize the right-hand side of \eqref{equ:proof-upper-bound:19}.
Numerically, an approximately optimal choice is
\begin{equation*}
    \alpha_1 = 0.1170 , \quad
    \alpha_2 = 1.8300 , \quad
    \alpha_3 = 1.4126 ,
\end{equation*}
which gives $C = 7.7878{...}$ (see Section~\ref{sec:numerical}), so that $C + o(1) < 7.788$ for all sufficiently large $x$, and \eqref{equ:main:2} follows.
This completes the proof of the upper bound in Theorem~\ref{thm:main}.

\section{Numerical considerations}\label{sec:numerical}

The author computed the numerical constant in the upper bound of Theorem~\ref{thm:main} using \textsf{SageMath}~\cite{SageMath} arbitrary-precision real interval arithmetic.
The code is available in a public repository~\cite{Repo}.
The logarithm and the arctangent functions are already implemented in \textsf{SageMath}, but the computation of the integral $I(t)$ relies on the following lemma.
Let $\Li_2$ denote the \emph{dilogarithm function}~\cite{MR2290758}, which is defined by $\Li_2(t) := \sum_{k=1}^\infty t^k / k^2$ for every $t \in [0, 1]$.
The dilogarithm function is implemented in \textsf{SageMath}.

\begin{lemma}\label{lem:dilog}
    Let $t > 0$ be a real number and let $K \geq 1$ be an integer.
    Then
    \begin{equation}\label{equ:dilog:1}
        I(t) = \sum_{k \,=\, 1}^\infty \frac{\Li_2(\mathrm{e}^{-kt})}{k}
    \end{equation}
    and
    \begin{equation}\label{equ:dilog:2}
        0 < I(t) - \sum_{k \,=\, 1}^K \frac{\Li_2(\mathrm{e}^{-kt})}{k} < \frac{\pi^2}{6} \cdot \frac{\mathrm{e}^{-(K+1)t}}{(K + 1)(1 - \mathrm{e}^{-t})} .
    \end{equation}
\end{lemma}
\begin{proof}
    From~\eqref{equ:curious-integral} and the fact that $\frac{\mathrm{d}}{\mathrm{d}s}\Li_2(\mathrm{e}^{-s}) = \log(1 - \mathrm{e}^{-s}) = -\varphi(s)$, it follows that
    \begin{align*}
        I(t) &= \sum_{k \,=\, 1}^\infty \int_{kt}^{(k+1)t} \! \varphi(s) H_{\lfloor s / t\rfloor} \mathrm{d}{s}
            = \sum_{k \,=\, 1}^\infty H_k \int_{kt}^{(k+1)t} \varphi(s) \, \mathrm{d}{s}
            = \sum_{k \,=\, 1}^\infty H_k \Big[{-}\Li_2(\mathrm{e}^{-s})\Big]_{s \,=\, kt}^{(k+1)t} \\
            &= \sum_{k \,=\, 1}^\infty H_k \big(\!\Li_2(\mathrm{e}^{-kt}) - \Li_2(\mathrm{e}^{-(k+1)t})\big)
            = \sum_{k \,=\, 1}^\infty (H_k - H_{k-1}) \Li_2(\mathrm{e}^{-kt})
            = \sum_{k \,=\, 1}^\infty \frac{\Li_2(\mathrm{e}^{-kt})}{k} ,
    \end{align*}
    where $H_0 := 0$ and the summation by parts is justified because $H_K \Li_2(\mathrm{e}^{-(K+1)t}) \to 0$ as $K \to +\infty$.
    This proves \eqref{equ:dilog:1}.
    Note that
    \begin{equation*}
        \Li_2(s) = \sum_{k \,=\, 1}^\infty \frac{s^k}{k^2}
        < \sum_{k \,=\, 1}^\infty \frac{s}{k^2} = \frac{\pi^2}{6} s ,
    \end{equation*}
    for every $s \in (0, 1)$.
    Hence,
    \begin{equation}\label{equ:dilog:3}
        \sum_{k \,=\, K + 1}^\infty \frac{\Li_2(\mathrm{e}^{-kt})}{k}
            <  \frac{\pi^2}{6} \cdot \frac1{K + 1} \sum_{k \,=\, K + 1}^\infty \mathrm{e}^{-kt}
            = \frac{\pi^2}{6} \cdot \frac{\mathrm{e}^{-(K+1)t}}{(K + 1)(1 - \mathrm{e}^{-t})} .
    \end{equation}
    Combining \eqref{equ:dilog:1} and \eqref{equ:dilog:3} yields the upper bound in \eqref{equ:dilog:2}, while the lower bound holds because every term of the series \eqref{equ:dilog:1} is positive.
\end{proof}

\bibliographystyle{amsplain-custom}
\bibliography{temp}

@misc{OEIS,
    author       = {{OEIS Foundation Inc.}},
    title        = {The {O}n-{L}ine {E}ncyclopedia of {I}nteger {S}equences},
    howpublished = {\url{https://oeis.org}},
    year         = {2026}
}

@misc{Erdos373,
    author       = {Bloom, Thomas},
    title        = {Erd{\H{o}}s {P}roblems},
    howpublished = {\url{https://www.erdosproblems.com/373}},
    year         = {2026}
}

@incollection {MR2280877,
    AUTHOR = {Hardy, G. H. and Ramanujan, S.},
    TITLE = {Asymptotic formul\ae\ for the distribution of integers of
    various types [{P}roc. {L}ondon {M}ath. {S}oc. (2) {\bf 16}
    (1917), 112--132]},
    BOOKTITLE = {Collected papers of {S}rinivasa {R}amanujan},
    PAGES = {245--261},
    PUBLISHER = {AMS Chelsea Publ., Providence, RI},
    YEAR = {2000},
    ISBN = {0-8218-2076-1},
    MRCLASS = {01A75},
    MRNUMBER = {2280877},
}

@book {MR1015093,
    AUTHOR = {Bingham, N. H. and Goldie, C. M. and Teugels, J. L.},
    TITLE = {Regular variation},
    SERIES = {Encyclopedia of Mathematics and its Applications},
    VOLUME = {27},
    PUBLISHER = {Cambridge University Press, Cambridge},
    YEAR = {1989},
    PAGES = {xx+494},
    ISBN = {0-521-37943-1},
    MRCLASS = {26A12 (11-01)},
    MRNUMBER = {1015093},
}

@article {MR4156441,
    AUTHOR = {De Koninck, Jean-Marie and Doyon, Nicolas and
    Razafindrasoanaivolala, A. Arthur Bonkli and Verreault,
    William},
    TITLE = {Bounds for the counting function of the {J}ordan--{P}\'olya
    numbers},
    JOURNAL = {Arch. Math. (Brno)},
    FJOURNAL = {Universitatis Masarykianae Brunensis. Facultas Scientiarum
    Naturalium. Archivum Mathematicum},
    VOLUME = {56},
    YEAR = {2020},
    NUMBER = {3},
    PAGES = {141--152},
    ISSN = {0044-8753,1212-5059},
    MRCLASS = {11B65 (11A41 11A51 11N05)},
    MRNUMBER = {4156441},
    MRREVIEWER = {Vilius\ Stakenas},
    DOI = {10.5817/am2020-3-141},
    URL = {https://doi.org/10.5817/am2020-3-141},
}

@article {MR2505102,
    AUTHOR = {Pemantle, Robin and Wilf, Herbert S.},
    TITLE = {Counting nondecreasing integer sequences that lie below a
    barrier},
    JOURNAL = {Electron. J. Combin.},
    FJOURNAL = {Electronic Journal of Combinatorics},
    VOLUME = {16},
    YEAR = {2009},
    NUMBER = {1},
    PAGES = {Paper 60, 7 pages},
    ISSN = {1077-8926},
    MRCLASS = {05A15 (05C81 60C05 60G50)},
    MRNUMBER = {2505102},
    MRREVIEWER = {David\ J.\ Grabiner},
    DOI = {10.37236/149},
    URL = {https://doi.org/10.37236/149},
}

@book {MR3363366,
    AUTHOR = {Tenenbaum, G\'erald},
    TITLE = {Introduction to analytic and probabilistic number theory},
    SERIES = {Graduate Studies in Mathematics},
    VOLUME = {163},
    EDITION = {Third},
    PUBLISHER = {American Mathematical Society, Providence, RI},
    YEAR = {2015},
    PAGES = {xxiv+629},
    ISBN = {978-0-8218-9854-3},
    MRCLASS = {11-02 (11Kxx 11Mxx 11Nxx)},
    MRNUMBER = {3363366},
    DOI = {10.1090/gsm/163},
    URL = {https://doi.org/10.1090/gsm/163},
}

@article {MR1576808,
    AUTHOR = {Rosser, Barkley},
    TITLE = {The {$n$}-th prime is greater than {$n \log n$}},
    JOURNAL = {Proc. London Math. Soc. (2)},
    FJOURNAL = {Proceedings of the London Mathematical Society. Second Series},
    VOLUME = {45},
    YEAR = {1939},
    NUMBER = {1},
    PAGES = {21--44},
    ISSN = {0024-6115},
    MRCLASS = {99-04},
    MRNUMBER = {1576808},
    DOI = {10.1112/plms/s2-45.1.21},
    URL = {https://doi.org/10.1112/plms/s2-45.1.21},
}

@manual{SageMath,
    KEY          = {Sage{M}ath},
    AUTHOR       = {{The Sage Developers}},
    TITLE        = {{S}age{M}ath, the {S}age {M}athematics {S}oftware {S}ystem ({V}ersion 10.7, {R}elease {D}ate: 2025-08-09)},
    NOTE         = {\url{https://www.sagemath.org}},
    YEAR         = {2025},
}

@misc{Repo,
    author       = {Sanna, Carlo},
    title        = {Companion code to the paper: ``{C}ounting {J}ordan--{P}{\'o}lya numbers''},
    howpublished = {available at: \url{https://github.com/carlo-sanna-math/jordan-polya-numbers}},
    year         = {2026},
}

@inproceedings {MR0422146,
    AUTHOR = {Erd{\H{o}}s, P.},
    TITLE = {Problems and results on number theoretic properties of
    consecutive integers and related questions},
    BOOKTITLE = {Proceedings of the {F}ifth {M}anitoba {C}onference on
    {N}umerical {M}athematics ({U}niv. {M}anitoba, {W}innipeg,
    {M}an., 1975)},
    SERIES = {Congr. Numer.},
    VOLUME = {XVI},
    PAGES = {25--44},
    PUBLISHER = {Utilitas Math., Winnipeg, MB},
    YEAR = {1976},
    MRCLASS = {10B15 (10L05)},
    MRNUMBER = {422146},
    MRREVIEWER = {J.\ M.\ Gandhi},
}

@article {MR2373957,
    AUTHOR = {Luca, Florian},
    TITLE = {On factorials which are products of factorials},
    JOURNAL = {Math. Proc. Cambridge Philos. Soc.},
    FJOURNAL = {Mathematical Proceedings of the Cambridge Philosophical
    Society},
    VOLUME = {143},
    YEAR = {2007},
    NUMBER = {3},
    PAGES = {533--542},
    ISSN = {0305-0041,1469-8064},
    MRCLASS = {11N64 (11D41)},
    MRNUMBER = {2373957},
    MRREVIEWER = {P.\ G.\ Walsh},
    DOI = {10.1017/S0305004107000308},
    URL = {https://doi.org/10.1017/S0305004107000308},
}

@article {MR0460262,
    AUTHOR = {Erd{\H{o}}s, P. and Graham, R. L.},
    TITLE = {On products of factorials},
    JOURNAL = {Bull. Inst. Math. Acad. Sinica},
    FJOURNAL = {Bulletin of the Institute of Mathematics. Academia Sinica},
    VOLUME = {4},
    YEAR = {1976},
    NUMBER = {2},
    PAGES = {337--355},
    ISSN = {0304-9825},
    MRCLASS = {10H25 (10A30)},
    MRNUMBER = {460262},
    MRREVIEWER = {Jean-Marc\ De\ Koninck},
}

@incollection {MR2290758,
    AUTHOR = {Zagier, Don},
    TITLE = {The dilogarithm function},
    BOOKTITLE = {Frontiers in number theory, physics, and geometry. {II}},
    PAGES = {3--65},
    PUBLISHER = {Springer, Berlin},
    YEAR = {2007},
    ISBN = {978-3-540-30307-7; 3-540-30307-3},
    MRCLASS = {33B30 (11G55)},
    MRNUMBER = {2290758},
    MRREVIEWER = {David\ M.\ Bradley},
    DOI = {10.1007/978-3-540-30308-4\_1},
    URL = {https://doi.org/10.1007/978-3-540-30308-4_1},
}

\end{document}